\documentclass[11pt,a4paper]{article}

\usepackage[utf8]{inputenc}
\usepackage[T1]{fontenc}
\usepackage[british]{babel}
\usepackage{lmodern}
\usepackage{amsmath,amsthm,amssymb,mathtools}
\usepackage[margin=1in]{geometry}
\usepackage{authblk}
\usepackage{graphicx}
\usepackage{booktabs}
\usepackage{tabularx}
\usepackage{array}
\usepackage{tikz}
\usetikzlibrary{arrows.meta,positioning,shapes.geometric,fit}
\usepackage{algorithm}
\usepackage{algpseudocode}
\usepackage{caption}
\usepackage{microtype}
\usepackage{hyperref}
\hypersetup{colorlinks=true,linkcolor=black,citecolor=black,urlcolor=black,
 pdftitle={Do-Calculus as an Incomplete Theory of Mechanistic Causation},
 pdfauthor={Hector Zenil}}
\newtheorem{theorem}{Theorem}[section]
\newtheorem{proposition}[theorem]{Proposition}

\newtheorem{corollary}[theorem]{Corollary}
\theoremstyle{definition}
\newtheorem{definition}[theorem]{Definition}

\newcommand{\doop}{\operatorname{do}}
\newcommand{\CE}{\operatorname{CE}}
\newcommand{\BDM}{\operatorname{BDM}}
\newcommand{\CTM}{\operatorname{CTM}}
\newcommand{\AID}{\operatorname{AID}}
\newcommand{\Law}{\operatorname{Law}}
\newcommand{\Exec}{\operatorname{Exec}}
\newcommand{\An}{\operatorname{An}}
\newcommand{\Pa}{\operatorname{Pa}}
\newcommand{\Err}{\operatorname{Err}}

\newcommand{\indep}{\perp\!\!\!\perp}

\title{\vspace{-1.5cm}Beyond Do-Calculus: From Distributional Identifiability to Algorithmic Mechanistic Causation}
\author[1,2,3]{Hector Zenil\thanks{hector.zenil@kcl.ac.uk}}
\affil[1]{\normalsize Oxford Immune Algorithmics, Oxford University Innovation and London Institute for Healthcare Engineering, London, U.K.}
\affil[2]{\normalsize School of Biomedical Engineering and Imaging Sciences, Department of Biomedical Computing, King's Institute for AI, King's College London, U.K.}
\date{}

\begin{document}
\maketitle

\begin{abstract}
Judea Pearl's do-calculus is sound and complete for identifying interventional distributions from observational distributions under specified causal graphical assumptions. However, here we examine its limits in interpreting completeness as mechanistic causal explanation. We formalise a distributional non-identifiability argument and give exact Bernoulli/XOR examples, including two models with the same minimal causal graph, in which identical interventional marginals conceal different unit-level counterfactual responses. A complementary construction uses the provably normal binary Champernowne sequence: maximal limiting finite-block entropy coexists with a short deterministic generator. We use $\pi$ as an intuitive conditional example, distinguishing verified finite-prefix regularities from its unproved infinite normality. Building on algorithmic probability, the Coding Theorem Method (CTM), the Block Decomposition Method (BDM) and Algorithmic Information Dynamics (AID), we formulate inference over programmes whose local edits predict coherent perturbation responses. Conditional AID is expressed through compiler costs between candidate programme sets, with explicit description-length bounds and resource-bounded pseudocode. We prove a conservative embedding result: a finite acyclic structural causal model with computable mechanisms and a computable exogenous sampler can be implemented as a modular programme, and each variable-setting intervention becomes a local patch with exactly the same output law. Counterfactuals and effectively solvable differential equations are incorporated without claiming unique recovery from finite observations.

\medskip
\noindent\textbf{Keywords:} causality; do-calculus; structural causal models; algorithmic probability; Algorithmic Information Dynamics; Borel normality; programme synthesis; counterfactuals; dynamical systems.
\end{abstract}

\section{Introduction}

Consider two binary structural models. In both, $X$ and an unobserved variable $U$ are independent fair bits. The first model sets $Y=U$; the second sets $Y=X\oplus U$, where $\oplus$ denotes exclusive OR. Observationally, both models generate the same joint distribution: $X$ and $Y$ are independent fair bits. Under either intervention $\doop(X=0)$ or $\doop(X=1)$, both models again generate the same distribution for $Y$, namely a fair bit. Yet the mechanisms are not causally equivalent. In the first model, changing $X$ never changes $Y$ at fixed $U$; in the second, changing $X$ always changes $Y$ at fixed $U$. The population distribution averages away a causal dependence that is present at every individual exogenous state.

This elementary construction isolates the central distinction of this paper. A calculus may be complete for identifying distributions under interventions and nevertheless be incomplete as a theory for identifying the mechanisms that generate those distributions. Pearl's \emph{do}-calculus is a landmark contribution because it formally separates seeing from doing and supplies complete rules for a well-defined identification problem in causal graphical models~\cite{Pearl1995,Pearl1994,Pearl2009,HuangValtorta2006,ShpitserPearl2006}. The result does not, however, imply that probability distributions uniquely determine mechanisms, that every scientifically relevant causal distinction produces a distributional contrast, or that the graphical model itself can be recovered without additional assumptions.

We distinguish correlation, statistical dependence and causal identification. Pearson correlation detects only a particular linear association; independence concerns the full joint distribution; causal identification combines distributions with assumptions about interventions and mechanisms. These are not interchangeable notions. When we criticise a distribution-limited account, the limitation concerns its specified input and target, not the mere use of probability. A probability distribution over programmes can itself encode mechanistic hypotheses. The question is which distinctions the observations, interventions and model assumptions actually determine.

We call a causal target \emph{distributional} when it requests an intervention-indexed probability law, and \emph{mechanistic} when it also requests the generating rule, programme, equation or modular response. The earlier terminology ``weak'' and ``strong'' is used only in this relative sense. It does not demote a correctly identified treatment effect, nor does ``strong'' mean the unrelated spacetime condition called strong causality in relativity. Recovering a mechanism requires distinguishing models beyond the particular distributional target, not abandoning probabilistic reasoning.

Algorithmic information theory supplies a natural language for that richer question. A finite observation can be generated by many programmes, but those programmes are not equally plausible under algorithmic probability. Short generative descriptions receive greater prior weight; additional observations and controlled perturbations eliminate programmes that fail to reproduce coherent changes. The Coding Theorem Method (CTM) approximates algorithmic probability for small objects, the Block Decomposition Method (BDM) extends local estimates to larger objects while retaining frequency-based information at longer range, and Algorithmic Information Dynamics (AID) studies how algorithmic descriptions change under perturbation~\cite{DelahayeZenil2012,ZenilEtAl2018BDM,ZenilEtAl2019NMI,ZenilEtAl2019iScience,ZenilKianiTegner2023}.

The contribution of this paper is fourfold. First, we delimit the completeness claim of \emph{do}-calculus by proving a general impossibility result for mechanism identification from distributional signatures and by giving an exact causal-cancellation example. Secondly, we formulate AID over posterior-weighted sets of candidate programmes and introduce a conditional compiler formalism that quantifies the programme changes required to map pre-intervention mechanisms into post-intervention mechanisms. Thirdly, we prove that computable structural causal models and their interventions embed exactly into modular programmes. This establishes a precise sense in which programme-space causation preserves the central operational contribution of \emph{do}-calculus rather than merely opposing it. Fourthly, we extend the construction to counterfactuals, equations and dynamical systems, while explicitly separating what is proved from what remains a computational research programme.

The resulting position is deliberately asymmetric. We accept the internal soundness and completeness of \emph{do}-calculus for its stated identification domain. We reject only the stronger interpretation that this settles causation as mechanism. AID is not claimed to compute the uncomputable or to identify every finite-data mechanism uniquely. It instead enlarges the representational and inferential target: probability distributions remain available as a practical layer, but programmes, equations and structured perturbations become first-class causal objects.

\section{Preliminaries}
\label{sec:preliminaries}

We write $P_X(x)$ for the mass function of a discrete random variable $X$ on a finite or countable alphabet $\mathcal X$, and use base-two logarithms. For $0\log 0=0$, Shannon entropy and mutual information are
\begin{align}
H(X)&=-\sum_x P_X(x)\log_2 P_X(x),\label{eq:shannon}\\
I(X;Y)&=\sum_{x,y}P(x,y)\log_2\frac{P(x,y)}{P_X(x)P_Y(y)}.\label{eq:mi}
\end{align}
The Kullback--Leibler divergence is
\begin{equation}
D_{\mathrm{KL}}(P\Vert Q)=\sum_x P(x)\log_2\frac{P(x)}{Q(x)}.
\label{eq:kl}
\end{equation}
It is infinite when $P(x)>0$ and $Q(x)=0$ for some $x$. More generally, for convex $f$ with $f(1)=0$,
$D_f(P\Vert Q)=\sum_x Q(x)f(P(x)/Q(x))$, with the usual limiting conventions at zero. These quantities describe specified probability laws; none alone identifies a causal mechanism. A Markov chain $A\to B\to C$ means $A\indep C\mid B$, and entails the data-processing inequality $I(A;C)\le I(A;B)$~\cite{Shannon1948,CoverThomas2006}. This applies to algorithmic as well as statistical post-processing. We distinguish entropy of a random variable from empirical block entropy computed along one deterministic sequence.

A finite acyclic structural causal model (SCM) is a tuple
\begin{equation}
\mathcal M=(\mathbf U,\mathbf V,\mathbf F,P_{\mathbf U}),
\end{equation}
where $\mathbf U$ are exogenous variables, $\mathbf V=\{V_1,\ldots,V_n\}$ are endogenous variables, $\mathbf F=\{f_1,\ldots,f_n\}$ are assignments
\begin{equation}
V_i:=f_i(\Pa_i,U_i),
\end{equation}
and $P_{\mathbf U}$ is a distribution over exogenous states. Acyclicity permits evaluation in a topological order. The intervention $\doop(X=x)$ replaces the structural assignment for $X$ by the constant assignment $X:=x$, leaving the remaining assignments unchanged. The resulting distribution is denoted $P_{\mathcal M}(\mathbf V\mid\doop(X=x))$.

For a family $\mathcal I$ of permitted interventions and observables $\mathbf O\subseteq\mathbf V$, define the distributional intervention signature
\begin{equation}
\mathfrak S_{\mathcal I}(\mathcal M)
=\bigl(\iota\mapsto P_{\mathcal M}^{\iota}(\mathbf O)\bigr),
\qquad \iota\in\mathcal I.
\label{eq:signature}
\end{equation}
The null intervention is included when observational data are available. Equality of signatures means equality for each intervention label, not equality of two unordered collections. Models with identical signatures may still have different structural functions or different couplings between counterfactual outcomes. Unless stated otherwise, finite/countable variables are used; continuous cases require their corresponding measurable and computable representations.

Fix a universal prefix Turing machine $U$. For a finite binary object $o$, its prefix Kolmogorov complexity is
\begin{equation}
K_U(o)=\min\{|p|:U(p)=o\},
\label{eq:K}
\end{equation}
and its conditional complexity is
\begin{equation}
K_U(o\mid z)=\min\{|p|:U(p,z)=o\}.
\label{eq:conditionalK}
\end{equation}
The Solomonoff--Levin algorithmic probability is the semimeasure
\begin{equation}
m_U(o)=\sum_{p:U(p)=o}2^{-|p|}.
\label{eq:m}
\end{equation}
Here $|p|$ is the number of bits in a self-delimiting description, $U(p)=o$ means that execution halts with output $o$, and $\{0,1\}^{*}$ denotes the set of finite binary strings. Prefix-free domains give $\sum_o m_U(o)\le1$; the missing mass includes non-halting computations. Kolmogorov, Solomonoff and Chaitin developed the foundational programme-size viewpoint~\cite{Kolmogorov1965,Solomonoff1964,Chaitin1969}. For an optimal prefix machine, the coding theorem gives $K_U(o)=-\log_2m_U(o)+O(1)$~\cite{Levin1974,LiVitanyi2019,Calude2002}. The notation $O(1)$ means a constant independent of the object, not necessarily a small numerical error. Changing the optimal reference machine changes complexity by at most a machine-dependent additive constant. This can matter substantially for short objects.

An object is algorithmically simple when it has a short generating description relative to its size. High Shannon entropy of a selected feature need not imply high $K_U$ of the object. Conversely, a short programme is a candidate explanation, not proof of its historical or physical origin. We use $U$ for the universal machine and $\mathbf U$ for SCM exogenous variables; the isolated binary variable $U$ in the examples is explicitly identified there. For stochastic programmes, $\Exec(p,\omega)$ denotes execution with an external random tape $\omega$; its probability law must not be confused with the deterministic output $U(p)$.

\subsection{Preliminaries}

Exact values of $K_U$ and $m_U$ are not computable. CTM estimates the algorithmic probability of small objects from the empirical output distribution of a finite, exhaustively or systematically explored class $\mathcal T$ of small machines. If $\mathcal T_\downarrow$ is the subset that halts within a justified or declared cut-off, then
\begin{equation}
\widehat m_{\mathrm{CTM}}(o)
=
\frac{|\{T\in\mathcal T_\downarrow:T\text{ outputs }o\}|}{|\mathcal T_\downarrow|},
\qquad
\CTM(o)=-\log_2\widehat m_{\mathrm{CTM}}(o).
\label{eq:ctm}
\end{equation}
The denominator is required to be non-zero. Unobserved outputs have zero empirical mass and must receive an explicitly declared back-off code if a finite practical score is required. The machine formalism, input convention, halting cut-off and normalisation are part of the estimator. A fully enumerated finite machine class is not the universal ensemble: CTM is a finite estimator, not an exact oracle for $K_U$, even on short strings~\cite{DelahayeZenil2012,SolerToscanoEtAl2014}.

For a larger object $o$, let $\mathcal B_k(o)=\{(b_i,n_i)\}_{i=1}^r$ be a chosen decomposition into distinct blocks $b_i$ of size $k$ with multiplicities $n_i$. BDM is
\begin{equation}
\BDM_k(o)=\sum_{i=1}^{r}\left(\CTM(b_i)+\log_2 n_i\right).
\label{eq:bdm}
\end{equation}
The CTM term scores structure inside each block; multiplicities aggregate repetition information across the decomposition. This is the useful local-algorithmic/longer-range-statistical combination studied in~\cite{ZenilEtAl2018BDM}. It does not encode every spatial arrangement or arbitrary long-range dependence. In particular, the unnormalised expression in~\eqref{eq:bdm} is not the Shannon block entropy $-\sum_i(n_i/N)\log_2(n_i/N)$, where $N=\sum_i n_i$. The published description that BDM behaves like entropy when accuracy is lost is an approximation-regime statement, not a general entropy-rate convergence theorem for fixed block size. We make that distinction explicit in Section~\ref{sec:evidence-limitations}.

A programme $p$ denotes a computable generative model, potentially including a simulator, a graph, an equation and a numerical solver. An admissible perturbation $\pi$ is a computable edit applied to an object, programme or programme module. At the object level, a basic AID score is
\begin{equation}
\Delta_\pi(o)=\widehat K(\pi(o))-\widehat K(o),
\label{eq:aid-basic}
\end{equation}
where $\widehat K$ is CTM, BDM or another declared estimator. At the mechanism level, AID compares programme hypotheses before and after perturbation and asks whether one compact model predicts the observed family of changes~\cite{ZenilEtAl2019NMI,ZenilEtAl2019iScience,ZenilKianiTegner2023}. With the sign convention in~\eqref{eq:aid-basic}, a positive value means the edited object is estimated to require more description. This score is a sensitivity statistic, not by itself an identified causal effect. The use of $\pi$ for a perturbation operator will always be explicit; $\pi$ as a mathematical constant appears only in the normal-sequence example. Programme-set posteriors and compiler costs below are a proposed operational formalisation built on these methods, rather than an assertion that every displayed formula is an existing AID theorem.

\section{What the Completeness of Do-Calculus Does and Does Not Establish}
\label{sec:do-calculus}

For disjoint sets of variables $X,Y,Z,W$ in a causal DAG $G$, Pearl's three rules may be written as follows~\cite{Pearl1995,Pearl1994,Pearl2009}:
\begin{enumerate}
\item Insertion or deletion of observations:
\begin{equation}
P(y\mid\doop(x),z,w)=P(y\mid\doop(x),w)
\end{equation}
if $(Y\indep Z\mid X,W)_{G_{\bar X}}$.
\item Action or observation exchange:
\begin{equation}
P(y\mid\doop(x),\doop(z),w)=P(y\mid\doop(x),z,w)
\end{equation}
if $(Y\indep Z\mid X,W)_{G_{\bar X,\underline Z}}$.
\item Insertion or deletion of actions:
\begin{equation}
P(y\mid\doop(x),\doop(z),w)=P(y\mid\doop(x),w)
\end{equation}
if $(Y\indep Z\mid X,W)_{G_{\bar X,\bar Z(W)}}$.
\end{enumerate}
Here $G_{\bar X}$ removes incoming arrows into $X$, $G_{\underline Z}$ removes outgoing arrows from $Z$, and the independence condition is graphical $d$-separation, which blocks all paths active under the stated conditioning set. In Rule~3,
\begin{equation}
Z(W)=Z\setminus\An_{G_{\bar X}}(W),
\label{eq:z-w-definition}
\end{equation}
where $\An_H(W)$ is the set of ancestors of $W$ in graph $H$. Incoming arrows are deleted into this subset of $Z$, not ``all arrows except those from $W$''. Equalities hold where the conditional probabilities are defined. Faithfulness, the converse assertion that observed independences imply graphical separations, is not needed for the validity of these rules. Together with probability manipulations, the rules are complete for their identification domain~\cite{HuangValtorta2006,ShpitserPearl2006}: every identifiable target in that domain has a valid derivation. Failure to find a derivation by hand is not itself a non-identifiability proof.

The graph and model class are part of the premises; the target is a probability distribution under intervention; and completeness concerns whether that distribution is invariant across models compatible with the supplied graphical and observational information. It is not a theorem that the true graph is identifiable from arbitrary data, that the structural functions are uniquely recoverable, or that every mechanistic distinction changes the target distribution.

The analogy with universal compression is useful only when stated carefully. A universal code for a specified stationary source class approaches the Shannon entropy rate; it is not thereby universal as a mechanism-discovery procedure. Likewise, the completeness of \emph{do}-calculus is universality with respect to a specified distributional identification task, not universality over all scientific meanings of causal explanation. The correct criticism is therefore one of scope, not internal validity.

\begin{definition}[Distributional and mechanistic causal targets]
A distributional causal target is a functional of one or more interventional distributions, such as $P(Y\mid\doop(X=x))$ or an average treatment effect. A mechanistic causal target is an equivalence class of generating structures, programmes or equations together with their modular response to perturbations. We call the former a weak target and the latter a strong target solely to indicate the amount of structural information requested.
\end{definition}

The distinction prevents two opposite mistakes. One mistake is to infer mechanism directly from association. The other is to infer that a complete calculus of interventional distributions is therefore a complete calculus of mechanism. The next section shows formally why the second inference fails.

\section{Distributional Equivalence and Causation Without Distributional Effect}
\label{sec:nonidentifiability}

\begin{theorem}[Distributional non-identifiability of mechanism]
\label{thm:distributional-no-go}
Let $\mathfrak M$ be a class of causal mechanisms and $\mathcal I$ a family of allowed interventions. Suppose that two mechanisms $\mathcal M_1,\mathcal M_2\in\mathfrak M$ are structurally distinct but satisfy
\begin{equation}
\mathfrak S_{\mathcal I}(\mathcal M_1)=\mathfrak S_{\mathcal I}(\mathcal M_2).
\end{equation}
For any target $\psi$ with $\psi(\mathcal M_1)\ne\psi(\mathcal M_2)$, no estimator whose input is restricted to that signature can be correct for both models. Under equal prior probabilities for the two models, a binary decision rule has success probability at most $1/2$.
\end{theorem}

\begin{proof}
Let $A$ be any deterministic estimator of mechanism based only on the signature. Equality of signatures implies
\begin{equation}
A\!\left(\mathfrak S_{\mathcal I}(\mathcal M_1)\right)
=
A\!\left(\mathfrak S_{\mathcal I}(\mathcal M_2)\right),
\end{equation}
so $A$ cannot return different correct labels for both mechanisms. The same conclusion holds for a randomised estimator because its conditional output law is identical for identical inputs. For equal model priors the two input distributions coincide, so the sum of the two correct-decision probabilities is at most one. Identifying a separating target therefore requires additional evidence or restrictions that exclude one model. A preference induced by a prior is not an observational distinction.
\end{proof}

This is an elementary identifiability argument, not a new general impossibility theorem peculiar to AID. It separates a limitation of the available evidence from a limitation of computation. A richer hypothesis space can express distinctions missing from a coarse summary, and priors can rank them, but only discriminating evidence or justified restrictions can identify which mechanism generated the observations.

\begin{proposition}[Exact cancellation of a unit-level causal dependence]
\label{prop:xor}
Let $X,U\sim\mathrm{Bernoulli}(1/2)$ be independent. Consider
\begin{align}
\mathcal M_0:&\quad Y:=U,\\
\mathcal M_1:&\quad Y:=X\oplus U.
\end{align}
Let the permitted interventions be $\mathcal I=\{\varnothing,\doop(X=0),\doop(X=1)\}$. Then $\mathcal M_0$ and $\mathcal M_1$ have identical observational and interventional distributions over $(X,Y)$, but $X$ is structurally irrelevant to $Y$ in $\mathcal M_0$ and structurally relevant at every fixed $u$ in $\mathcal M_1$.
\end{proposition}

\begin{proof}
In both models, observationally $P(X=x,Y=y)=1/4$ for every $x,y\in\{0,1\}$. Under $\doop(X=x)$, $Y=U$ in $\mathcal M_0$ and $Y=x\oplus U$ in $\mathcal M_1$; either expression is a fair bit, so
\begin{equation}
P_{\mathcal M_0}(Y=1\mid\doop(X=x))
=
P_{\mathcal M_1}(Y=1\mid\doop(X=x))
=\frac12.
\end{equation}
Nevertheless, for every $u$, the potential outcomes in $\mathcal M_1$ satisfy
\begin{equation}
Y_0(u)=u\neq 1\oplus u=Y_1(u),
\end{equation}
whereas in $\mathcal M_0$, $Y_0(u)=Y_1(u)=u$. Thus the population-level distributional effect cancels exactly in $\mathcal M_1$ even though changing $X$ changes $Y$ at every fixed exogenous state.
\end{proof}

\begin{figure}[ht]
\centering
\begin{tikzpicture}[>=Stealth,node distance=1.8cm,every node/.style={font=\small}]
\node[draw,rounded corners,minimum width=3.1cm,minimum height=1cm] (m0) {$\mathcal M_0: Y:=U$};
\node[draw,rounded corners,minimum width=3.1cm,minimum height=1cm,right=4.1cm of m0] (m1) {$\mathcal M_1: Y:=X\oplus U$};
\node[below=0.9cm of m0,align=center] (d0) {$P(X,Y)=1/4$ for all pairs\\$P(Y=1\mid\doop(X=x))=1/2$};
\node[below=0.9cm of m1,align=center] (d1) {$P(X,Y)=1/4$ for all pairs\\$P(Y=1\mid\doop(X=x))=1/2$};
\draw[->] (m0) -- (d0);
\draw[->] (m1) -- (d1);
\node[draw,dashed,fit=(d0)(d1),inner sep=7pt,label=below:{Identical distributional signature}] {};
\node[above=0.5cm of m0,align=center] {No structural\\dependence on $X$};
\node[above=0.5cm of m1,align=center] {Dependence on $X$\\for every fixed $u$};
\end{tikzpicture}
\caption{Two structurally different mechanisms with identical observational and $X$-interventional distributions. The example establishes a limitation of the distributional target, not an error in the \emph{do}-calculus derivation of that target.}
\label{fig:xor}
\end{figure}
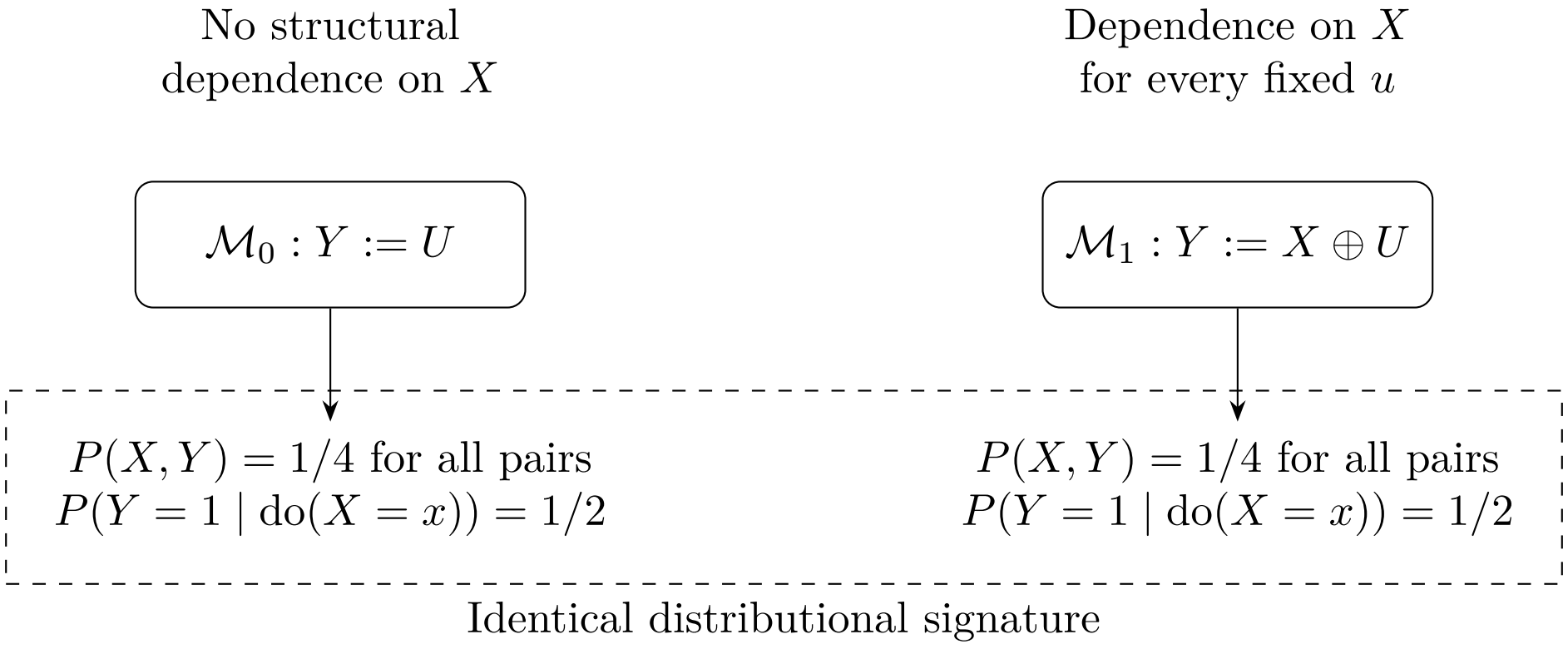

The proposition makes the slogan ``causation does not imply correlation'' precise in one important sense. Even a universal unit-level structural response need not produce an average distributional contrast after marginalisation over an exogenous variable. Full SCM semantics can represent this distinction if the structural equation is supplied. The \emph{do}-calculus alone cannot discover which of the two equations generated the shared signature, because it is not a procedure for uniquely recovering structural equations from that signature.

The first pair has different minimal graphs. This does not challenge a theorem that takes the correct graph as input. A stronger variant holds even when the minimal graph is shared. Let $U$ be uniform on $\{0,1,2,3\}$ and independent of a fair $X$, and write $a(u)=\lfloor u/2\rfloor$, $b(u)=u\bmod2$. Consider
\begin{align}
\mathcal M_A:&\quad Y:=X\oplus b(U),\\
\mathcal M_B:&\quad Y:=(1-X)b(U)+Xa(U).
\label{eq:same-graph-models}
\end{align}
Both have the minimal graph $X\to Y\leftarrow U$: each parent can change the output while the other is held fixed. For either $x$, $Y$ is a fair bit in both models, both observationally conditional on $X=x$ and after $\doop(X=x)$. Their response pairs, however, are
\begin{equation}
\begin{array}{c|cccc}
u&0&1&2&3\\ \hline
(Y_0,Y_1)\text{ in }\mathcal M_A&(0,1)&(1,0)&(0,1)&(1,0)\\
(Y_0,Y_1)\text{ in }\mathcal M_B&(0,0)&(1,0)&(0,1)&(1,1).
\end{array}
\label{eq:same-graph-responses}
\end{equation}
Thus $P(Y_0\ne Y_1)$ is $1$ in $\mathcal M_A$ and $1/2$ in $\mathcal M_B$. This proves that knowing the graph and both treatment-specific marginal laws need not identify their cross-world coupling. SCM counterfactual semantics represents the difference when the functions are supplied; AID cannot infer it from the common marginals alone either.

\subsection{A normal sequence with a short generator}
The next example concerns a different limitation: empirical randomness of an object's description need not reveal its computable origin. For integer base $b\ge2$, let $\operatorname{rep}_b(j)$ be the base-$b$ representation of the positive integer $j$, with no leading zero, and concatenate these strings:
\begin{equation}
c_b=\operatorname{rep}_b(1)\operatorname{rep}_b(2)\operatorname{rep}_b(3)\cdots,
\qquad C_b=(0.c_b)_b.
\label{eq:champernowne}
\end{equation}
In particular,
\begin{align}
C_2&=(0.\,1\,10\,11\,100\,101\,110\,111\,1000\cdots)_2,\\
C_{10}&=0.12345678910111213141516\ldots.
\end{align}
The spaces in the binary display show integer boundaries and are not digits. Champernowne proved decimal normality in 1933; the corresponding base-$b$ construction is also normal in its defining base, as covered by the normal-number construction literature~\cite{Champernowne1933,CopelandErdos1946,BaileyEtAl2012}.

For an infinite digit stream $s=s_1s_2\cdots$, let $s_{1:n}$ denote its first $n$ digits. If $w$ has length $k$, define its overlapping block frequency by
\begin{equation}
\widehat p_{k,n}(w)=\frac{1}{n-k+1}
\sum_{i=1}^{n-k+1}\mathbf 1\{s_i\cdots s_{i+k-1}=w\},\qquad n\ge k.
\label{eq:block-frequency}
\end{equation}
The symbol $\mathbf 1\{A\}$ equals one when statement $A$ holds and zero otherwise. Borel normality in base $b$ means that $\widehat p_{k,n}(w)\to b^{-k}$ for every fixed $k$ and every word $w\in\{0,\ldots,b-1\}^{k}$. It follows that the empirical entropy per digit at each fixed block length satisfies
\begin{equation}
\widehat H_k(s_{1:n})=-\frac1k\sum_w\widehat p_{k,n}(w)
\log_2\widehat p_{k,n}(w)\longrightarrow\log_2 b.
\label{eq:block-entropy-limit}
\end{equation}
The order of quantifiers matters: $k$ is fixed before taking $n\to\infty$. Normality does not assert a universal rate of convergence or every randomness property of independent samples.

\begin{proposition}[Maximal limiting block entropy need not imply a complex generator]
\label{prop:normal-computable}
For each fixed $b\ge2$, $c_b$ satisfies~\eqref{eq:block-entropy-limit}, whereas a fixed binary encoding of its first $n$ digits satisfies
\begin{equation}
K_U(c_b[1:n])\le K_U(n)+K_U(b)+O(1)=O(\log n).
\label{eq:normal-small-k}
\end{equation}
\end{proposition}
\begin{proof}
The first conclusion follows from the established normality of $C_b$ and continuity of entropy on the finite simplex of $b^k$ block frequencies. For the second, a fixed interpreter reads self-delimiting descriptions of $n$ and $b$, enumerates positive integers, prints their base-$b$ representations and stops after $n$ digits. This supplies the stated description. For a fixed base, the cost of specifying $b$ is constant.
\end{proof}

The contrast is exact: all limiting finite-block frequencies match a uniform source, yet the object has a compact deterministic construction. It is not a claim that every statistical procedure must fail. A test that explicitly generates $c_b[1:n]$ and compares the ordered data with it distinguishes the construction from uniform independent digits, whose probability of matching that particular prefix is $b^{-n}$. The test has introduced the generative hypothesis into its comparison. Bayesian model selection can also exploit this distinction. The lesson is that block-frequency summaries and their entropy do not exhaust the information relevant to mechanism.

Consider an observer receiving digits sequentially without being told their source. Using a probabilistic model is reasonable even when the stream is produced deterministically. This is analogous to a coin toss modelled through uncertainty in classical initial conditions rather than the absence of a generating dynamics~\cite{DiaconisHolmesMontgomery2007}. Probability can represent incomplete access to a mechanism; determinism alone does not invalidate a statistical model.

The computability of $\pi$ is not in doubt. For its fractional base-$b$ digit stream $d_b(\pi)$, a short algorithm gives the unconditional bound
\begin{equation}
K_U(d_b(\pi)[1:n])\le K_U(n)+K_U(b)+O(1).
\label{eq:pi-small-k}
\end{equation}
By contrast, infinite Borel normality of $\pi$ is not an established theorem in base two, ten or sixteen. Our normality claim for $\pi$ is explicitly conditional: \emph{if $\pi$ is normal in base $b$, then its fixed-length block frequencies and empirical block entropy satisfy~\eqref{eq:block-frequency}--\eqref{eq:block-entropy-limit}, while~\eqref{eq:pi-small-k} still gives a short generator}. The already-proved Champernowne example establishes that this coexistence is possible; no unproved property of $\pi$ is needed for Proposition~\ref{prop:normal-computable}.

There is an important distinction between this infinite statement and a published finite-prefix result. Bailey and colleagues tested $15\,925\,868\,541\,400$ bits of $\pi$ and found their block counts within the finite-string normality criterion used in that study~\cite{BaileyEtAl2012}. That result concerns the tested prefix and criterion, not every prefix or the infinite limit. A separate Bailey--Crandall theorem derives base-two normality from their additional dynamical Hypothesis~A; the hypothesis is not established in the cited work~\cite{BaileyCrandall2001}. Neither result licenses using infinite binary normality as an unconditional premise here.

To connect the example with programme perturbations, define the two output streams
\begin{equation}
X_j=d_b(\pi)_{2j-1},\qquad Y_j=d_b(\pi)_{2j},\qquad j\ge1.
\label{eq:pi-split}
\end{equation}
One programme can compute the digits and route them to these two channels. This supplies a common computational origin, not proof of a direct causal arrow from the odd channel to the even channel. Replacing already-emitted odd digits need not affect the even digits at all. Conversely, editing a shared upstream generator or its input can affect both. The distinction between upstream and downstream edits, rather than a bare claim of independence, is what makes this a useful mechanistic example.

A fixed, known deterministic infinite stream has a degenerate probability law, and hence no ensemble uncertainty; its empirical temporal block entropy can nevertheless be maximal in the limit. Confusing those different objects produces the apparent paradox. The entire ordered probability law could itself encode the generator's output. Our claim is therefore not that $\pi$ lies outside probability theory, or is indistinguishable by every computable test. It is that the same limited statistical description can conceal very different generating explanations. Entropy-deceiving graph constructions demonstrate a related dependence on the chosen observable or lossless representation~\cite{ZenilKianiTegner2017}.

\section{Algorithmic Causation and Perturbation-Coherent Inference}
\label{sec:aid}

Theorem~\ref{thm:distributional-no-go} does not imply that a hidden mechanism can be recovered without assumptions. AID expands the hypothesis language to computable generators and examines their responses to perturbations. This may retain ordered structure discarded by a frequency summary, but it does not automatically resolve observational or interventional equivalence. We distinguish the existing perturbation-based AID methodology from the programme-posterior and compiler formulation developed here.

Let $D_0$ be baseline data and let
\begin{equation}
\mathcal E=\{(\pi_j,D_j):j=1,\ldots,J\}
\end{equation}
be records of controlled or naturally interpreted perturbations, where $D_j$ is the observed response associated with perturbation $\pi_j$. For a prefix programme $p$, let $L(D_0\mid p)$ be a declared observation model and $L(D_j\mid\pi_j(p))$ its likelihood after the programme perturbation. Define the algorithmic posterior weight
\begin{equation}
w(p\mid D_0,\mathcal E)
=
\frac{2^{-|p|}L(D_0\mid p)\prod_{j=1}^{J}L(D_j\mid\pi_j(p))}
{\displaystyle\sum_q2^{-|q|}L(D_0\mid q)\prod_{j=1}^{J}L(D_j\mid\pi_j(q))},
\label{eq:program-posterior}
\end{equation}
where the sum ranges over a declared prefix-coded candidate class and the normalising constant is required to be finite and positive. The product assumes independent experimental records conditional on the mechanism and experiment settings; otherwise it is replaced by a joint likelihood. Programmes that fail to return the required observations receive zero likelihood. In a noise-free setting, likelihoods can be exact-match indicators; with measurement noise they specify a normalised observation model. For continuous data, densities and a common reference measure must be declared. Finite approximations restrict programme length, execution time and numerical precision, so their posterior is conditional on the searched class.

\begin{definition}[Perturbation-coherent mechanism]
A programme $p$ is perturbation-coherent for $(D_0,\mathcal E)$ when it reproduces the baseline observation and its edited versions reproduce the corresponding perturbation responses within the declared observation model. For $0<\gamma<1$, a posterior programme set $\Sigma_\gamma(D_0,\mathcal E)$ is a declared set carrying at least $1-\gamma$ of the posterior mass in~\eqref{eq:program-posterior}. In computation it is formed from finitely many retained candidates; ties and truncation conventions are reported.
\end{definition}

The definition separates two sources of evidence. Simplicity contributes through $2^{-|p|}$, and experimental coherence contributes through the likelihood of the entire perturbation family. A short programme that fits only the unperturbed data but fails systematic interventions loses posterior weight; a larger programme can be preferred if it predicts the responses. Causal discovery is therefore not equated with compression alone.

In practical AID, CTM and BDM are not used to enumerate the universal programme posterior exactly. They provide finite approximations to the algorithmic contribution of objects, modules and perturbations. CTM is most informative in the small-object range where output frequencies from small machines can be tabulated. BDM propagates these local scores to larger objects and incorporates multiplicities, so it retains ordinary statistical regularities when no deeper local programme is detected. When local algorithmic structure is inaccessible, the available score may primarily reflect repetitions and frequencies. When CTM resolves distinct local constructions, it can discriminate objects with similar empirical entropies. Neither outcome proves identification of the physical generator. A code-length surrogate such as BDM is not, without an explicitly normalised model class, an exact Solomonoff posterior or a guarantee of optimal Bayesian decisions.

This relationship also locates AID relative to earlier algorithmic approaches to causality. The algorithmic Markov condition and the independence-of-cause-and-mechanism programme use algorithmic mutual information to constrain causal factorisations~\cite{JanzingSchoelkopf2010,PetersJanzingSchoelkopf2017}. AID is complementary: it operationalises causal relevance through explicit perturbations of object and mechanism descriptions and seeks a programme-level account of the resulting dynamics.

\section{Conditional AID Through Compilers Between Programmes}
\label{sec:conditional-aid}

A conditional causal comparison requires more than scoring two objects separately. It requires describing how a mechanism before an intervention can be transformed into a mechanism after it. This motivates a compiler between programme descriptions.

\begin{definition}[Directional compiler complexity]
For programmes $p$ and $q$ on a fixed universal prefix machine $U$, define
\begin{equation}
\CE_U(p\to q)=K_U(q\mid p).
\label{eq:ce}
\end{equation}
It is the length of the shortest self-delimiting compiler or patch that produces $q$ when supplied with $p$.
\end{definition}

The quantity in~\eqref{eq:ce} is a directed conditional description length, not a metric. In implementation, one may approximate it by a prefix-coded edit script over abstract syntax trees, state diagrams or equation trees. Such an edit distance is representation-dependent and should be denoted $\widehat{\CE}$ rather than identified silently with exact conditional complexity.

\begin{proposition}[Basic compiler bounds]
\label{prop:compiler-bounds}
For finite binary programme descriptions $p,q,r$,
\begin{align}
\CE_U(p\to q)&\le K_U(q)+O(1)\le |q|+K_U(|q|)+O(1),\label{eq:rewrite-bound}\\
\CE_U(p\to r)&\le\CE_U(p\to q)+\CE_U(q\to r)+O(1).\label{eq:triangle-ce}
\end{align}
The directional quantity is generally asymmetric.
\end{proposition}
\begin{proof}
A compiler can ignore $p$ and run a shortest description that prints $q$. A self-delimiting literal description of $q$ first encodes its length and then its bits, proving~\eqref{eq:rewrite-bound}. To prove~\eqref{eq:triangle-ce}, a fixed interpreter composes a prefix description of the first compiler with a prefix description of the second; both boundaries can be decoded without an object-dependent overhead. For asymmetry, choose $z_n$ with $K_U(z_n)\ge n$ and embed it literally in a syntactically valid programme $p_{z_n}$ from which $z_n$ can be extracted by a fixed parser. Let $p_0$ be a fixed constant programme. Erasing the input and printing $p_0$ costs $O(1)$, whereas a compiler from $p_0$ to $p_{z_n}$ would also describe $z_n$, and so has length at least $n-O(1)$.
\end{proof}

The length overhead matters: $|q|+O(1)$ is valid when the target description belongs to a fixed, decidably parsed self-delimiting syntax, but is not a general prefix-complexity bound for arbitrary strings. Likewise, a literal delete-and-rewrite patch gives a bound of $|p|+|q|+O(\log(|p|+|q|))$ under a conventional self-delimiting patch code, rather than an unconditional equality.

The deletion-and-rewriting intuition has a separate exact symmetric form. Let $d_{\rm edit}(p,q)$ count unit-cost character insertions, deletions and substitutions. Reversing any edit path produces a path of equal cost, hence
\begin{equation}
d_{\rm edit}(p,q)=d_{\rm edit}(q,p)\le |p|+|q|.
\label{eq:symmetric-edit}
\end{equation}
The upper bound follows by deleting $p$ and inserting $q$. The same argument applies to a state-diagram edit system when each primitive has an equal-cost inverse. This counts edits, not the information needed to describe their payloads. A compiler may cheaply erase an unknown string yet require its full content to recreate it. Symmetry of edit count therefore does not imply symmetry of $\CE_U$.

Asymmetry is useful evidence of irreversible description loss or mechanistic refinement, but it is not by itself a proof of causal direction. A causal interpretation requires modularity, an intervention semantics and evidence that the relevant edit corresponds to a physically or experimentally admissible perturbation.

Let $\Sigma_0$ and $\Sigma_1$ be non-empty finite sets of candidate programmes before and after a declared intervention, with weights $w_0(p)\ge0$ normalised on $\Sigma_0$. Posterior weights on the post-intervention candidates may be used to construct $\Sigma_1$, but the following quantity tests membership, not mass transport. Fix a common modular representation, a prefix-coded class $\mathcal C_X$ of compilers whose patches touch only module $X$, and a tolerance $\varepsilon\in[0,1)$. Define
\begin{equation}
\mathrm{cAID}_{X,\varepsilon}(\Sigma_0\to\Sigma_1)
=
\min_{C\in\mathcal C_X}
\left\{
|C|:
\sum_{p\in\Sigma_0}w_0(p)\mathbf 1\{C(p)\in\Sigma_1\}\geq1-\varepsilon
\right\}.
\label{eq:caid}
\end{equation}
The minimum is $+\infty$ if no admissible compiler qualifies. A low value records that one short local edit maps most retained baseline mass into the target set. It does not measure the size of a change in $Y$, prove that a change occurred, or show that the retained programme set contains the true mechanism. For causal analysis it is accompanied by the outcome predictions and by validation of the edit's physical or experimental meaning.

\begin{algorithm}[ht]
\caption{Resource-bounded conditional AID by local compiler search}
\label{alg:caid}
\begin{algorithmic}[1]
\Require Finite sets $\Sigma_0,\Sigma_1$; normalised rational weights $w_0$; decidably specified local patch grammar $\mathcal C_X$; length budget $L$; time budget $T_{\max}$ per run; $\varepsilon\in[0,1)$
\Ensure A witnessed cost bound and compiler, or no witness within the budgets
\State $B\gets+\infty$; $C^\star\gets\bot$
\ForAll{valid descriptions $C\in\mathcal C_X$ with $|C|\le L$}
    \State $m\gets0$
    \ForAll{$p\in\Sigma_0$}
        \State Run $C(p)$ for at most $T_{\max}$ steps
        \If{the run halts with $q\in\Sigma_1$ and a valid local patch}
            \State $m\gets m+w_0(p)$
        \EndIf
    \EndFor
    \If{$m\ge1-\varepsilon$ and $|C|<B$}
        \State $B\gets|C|$; $C^\star\gets C$
    \EndIf
\EndFor
\State \Return $(B,C^\star)$, or ``no witness within $(L,T_{\max})$''
\end{algorithmic}
\end{algorithm}

Algorithm~\ref{alg:caid} uses rational weights representing a finite posterior approximation, so its threshold comparison is decidable. Exact membership in a finite set of encoded descriptions is also decidable. Under that test a returned compiler is a witness to an upper bound on~\eqref{eq:caid}; exhausting the budgets does not prove that the unbounded minimum is infinite. Replacing membership by output agreement, likelihood or a BDM tolerance defines a different, explicitly declared approximation. Low BDM discrepancy is not semantic equivalence, and equality of two arbitrary programme functions is not decidable in general. The point of Algorithm~\ref{alg:caid} is to expose rather than conceal those resource and validation choices.

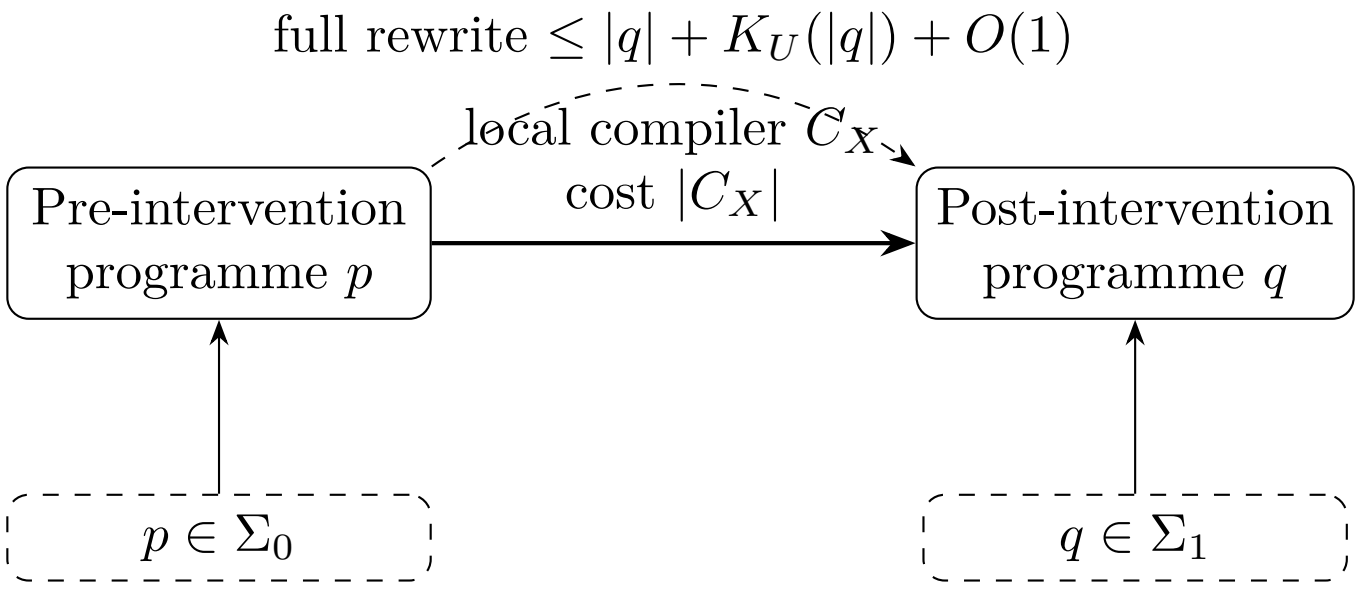
\begin{figure}[ht]
\centering
\begin{tikzpicture}[>=Stealth,node distance=3.2cm,every node/.style={font=\small,align=center}]
\node[draw,rounded corners,minimum width=2.8cm,minimum height=1cm] (p) {Pre-intervention\\programme $p$};
\node[draw,rounded corners,minimum width=2.8cm,minimum height=1cm,right=of p] (q) {Post-intervention\\programme $q$};
\draw[->,thick] (p) -- node[above,align=center]{local compiler $C_X$\\cost $|C_X|$} (q);
\draw[->,dashed,bend left=35] (p.north east) to node[above,sloped]{full rewrite $\leq |q|+K_U(|q|)+O(1)$} (q.north west);
\node[below=1.15cm of p,draw,dashed,rounded corners,minimum width=2.8cm] (s0) {$p\in\Sigma_0$};
\node[below=1.15cm of q,draw,dashed,rounded corners,minimum width=2.8cm] (s1) {$q\in\Sigma_1$};
\draw[->] (s0) -- (p);
\draw[->] (s1) -- (q);
\end{tikzpicture}
\caption{Conditional AID compares posterior programme sets through local compilers. A short admissible patch describes the transformation; its causal interpretation additionally requires outcome validation and justified intervention semantics.}
\label{fig:compiler}
\end{figure}

\section{Rewriting the Do-Calculus in the Language of Algorithmic Causality}
\label{sec:rewrite-do}

A rigorous generalisation claim should begin with an exact embedding, not with an analogy between BDM and Shannon entropy. The following theorem supplies that embedding.

\begin{theorem}[Compilation of a computable SCM into a modular programme]
\label{thm:scm-embedding}
Let $\mathcal M=(\mathbf U,\mathbf V,\mathbf F,P_{\mathbf U})$ be a finite acyclic SCM with finite or countable encoded state spaces. Suppose its structural functions are computable and defined on the states reached under the interventions considered, and $P_{\mathbf U}$ is sampled by a computable procedure using independent fair random bits and halting almost surely. Then a modular stochastic programme $p_{\mathcal M}$ has observational output law $P_{\mathcal M}(\mathbf V)$. For each finitely encoded intervention $\doop(X=x)$ there is a local compiler $C_{X=x}$ such that
\begin{equation}
\Law_{\omega\sim\lambda}\!\left(\Exec(C_{X=x}(p_{\mathcal M}),\omega)\right)
=P_{\mathcal M}(\mathbf V\mid\doop(X=x)),
\label{eq:embedding-law}
\end{equation}
where $\lambda$ is the fair-bit law on random tapes. With a fixed modular interface,
\begin{equation}
|C_{X=x}|\le K_U(\langle X,x\rangle)+O(1),
\label{eq:patch-bound}
\end{equation}
where $\langle X,x\rangle$ is a self-delimiting code for the addressed variable and value.
\end{theorem}
\begin{proof}
The programme first uses $\omega$ to sample the joint exogenous state, retaining any dependencies in $P_{\mathbf U}$. It then evaluates the structural assignments in topological order and outputs $\mathbf V$. The compiler replaces only the addressed assignment by $X:=x$ and preserves every other module. For each exogenous realisation this is the same substitution used in the SCM intervention. Marginalising those equal outputs over the same exogenous law proves~\eqref{eq:embedding-law}. A shortest description of the pair $(X,x)$ and a fixed patch interpreter give~\eqref{eq:patch-bound}.
\end{proof}

The result is a constructive translation of SCM semantics, not a discovery theorem. In a fixed $n$-module representation, addressing one module costs $O(\log n)$ bits, so a simple constant assignment can have a short patch even when its effect is unidentifiable from observational data. Neither high correlation nor success of an identification algorithm is needed for this syntactic fact. Continuous-state extensions require effective representations and cannot silently use arbitrary uncomputable real parameters.

\begin{corollary}[Distributional subsumption]
\label{cor:do-subsumption}
If a causal effect is identifiable by \emph{do}-calculus in a computable acyclic SCM, then the identified interventional distribution is exactly the output law of the corresponding locally patched modular programme.
\end{corollary}

\begin{proof}
Soundness gives equality between a valid identification formula and the SCM's intervention law; completeness ensures a derivation for identifiable queries in the stated domain. Theorem~\ref{thm:scm-embedding} gives that same law by patched execution.
\end{proof}

This corollary establishes the defensible sense in which programme-space causation contains \emph{do}-calculus. It does not assert that CTM or BDM will necessarely discover the correct SCM from finite data. It says that once an SCM is among the candidate computable mechanisms, its intervention semantics and every identifiable \emph{do}-calculus result are preserved exactly. AID then enlarges the search space to alternative computable mechanisms and enlarges the perturbation language beyond variable clamping.

The embedding preserves Pearl's three equalities rather than replacing graphical conditions by unproved ``algorithmic independence'' tests. For a fixed computable SCM, the induced distributions are identical, so any do-calculus derivation remains valid. When averaging over several candidate programmes, an observation may change their posterior weights; a rule established separately inside each programme need not survive that reweighting unless its conditions also hold in the enlarged model.

The split-$\pi$ generator gives concrete programme counterparts for the three rules. These examples assume the generator and module semantics are specified; they illustrate execution, not automatic recovery of that generator from digits.

Add a diagnostic variable $Z$ drawn independently of the digit generator, the extraction offset and every exogenous source relevant to $Y$. Reading $Z$ neither edits the programme nor informs its outcome-generating modules. For any fixed existing patch $a$, $P(Y\mid\doop(a),Z)=P(Y\mid\doop(a))$. This is an observation-deletion example without loss of generalisation. Merely calling a variable ``logging'' would not suffice: a log correlated with hidden mechanism choices could be informative.

Let $R$ be an independently randomised root parameter with positive probability at each allowed offset $r$, and let the fixed programme extract digits at positions shifted by $R$. Because no hidden common cause links $R$ to the generator or other inputs, conditioning on $R=r$ and replacing its assignment by $R:=r$ give the same remaining input law and extraction code. Consequently $P(Y\mid\doop(R=r))=P(Y\mid R=r)$. The equality follows from exogeneity and the specified module structure, not from the fact that shifting is a short edit.

Suppose separate immutable extractors produce the odd and even channels in~\eqref{eq:pi-split}. A patch that overwrites the final odd output has no data-flow path to the even output. Thus deleting that patch leaves $Y$ unchanged for each fixed input and hence in distribution. The claim would fail if the patch also altered shared mutable state, the upstream generator, or an output on which we condition. This is the programme-level reason a common source does not imply a direct odd-to-even causal effect.

These correspondences are sufficient examples with explicit semantics, not a complete calculus for arbitrary programmes. BDM is a practical approximation layer, not the proof of embedding. An implementation may include ordinary conditional probability tables as candidate modules and use the same front-door or back-door functional as conventional identification. It then reproduces that statistical calculation by construction. No assertion that BDM converges to arbitrary conditional probabilities is needed.

The smoking--tar--cancer graph is an iconic pedagogical example of front-door identification. It should not be presented as a historical reconstruction of how the causal effect of smoking was established. Let $S$ denote smoking, $T$ tar deposition, $C$ cancer and $U$ an unobserved common cause of $S$ and $C$. Assume that all directed effects of $S$ on $C$ pass through $T$, there is no unblocked back-door path from $S$ to $T$, and conditioning on $S$ blocks all back-door paths from $T$ to $C$. For discrete variables with the necessary positive conditionals,
\begin{equation}
P(c\mid\doop(s))
=
\sum_tP(t\mid s)\sum_{s'}P(c\mid t,s')P(s').
\label{eq:frontdoor}
\end{equation}

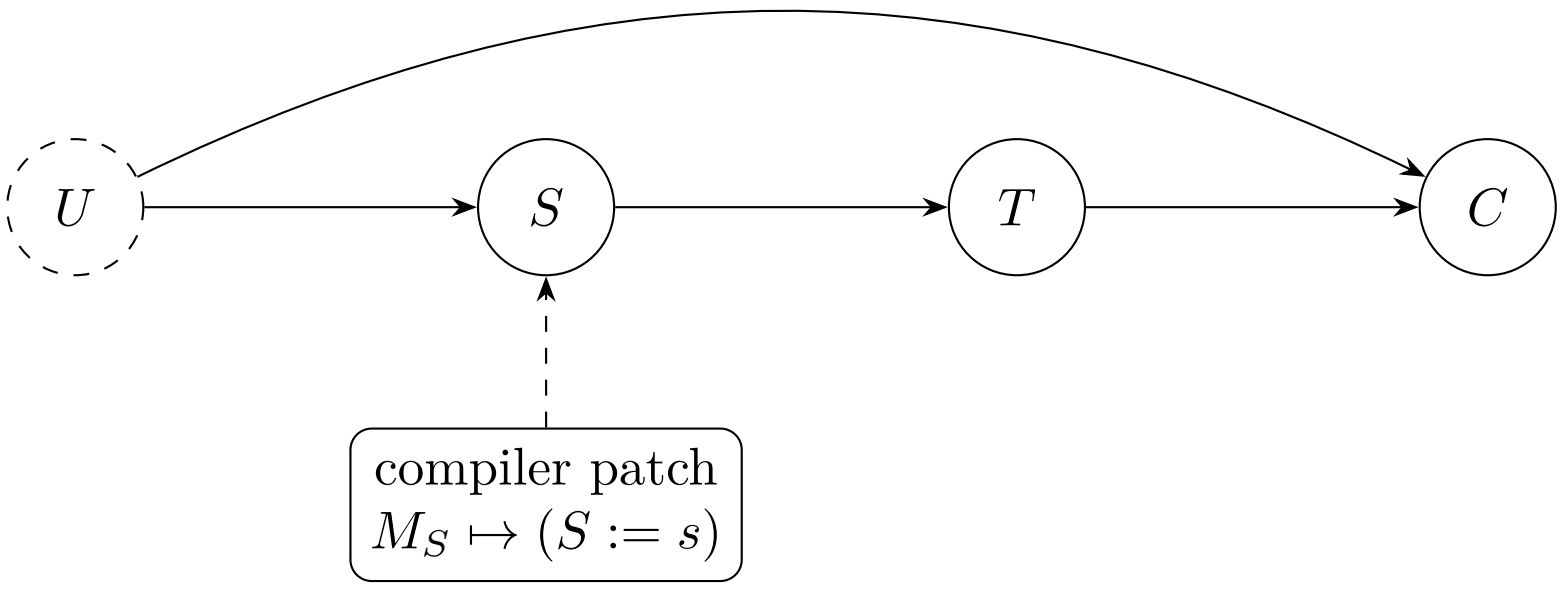
\begin{figure}[ht]
\centering
\begin{tikzpicture}[>=Stealth,node distance=2.2cm,every node/.style={font=\small}]
\node[draw,dashed,circle,minimum size=9mm] (u) {$U$};
\node[draw,circle,minimum size=9mm,right=of u] (s) {$S$};
\node[draw,circle,minimum size=9mm,right=of s] (t) {$T$};
\node[draw,circle,minimum size=9mm,right=of t] (c) {$C$};
\draw[->] (u) -- (s);
\draw[->] (u) to[bend left=26] (c);
\draw[->] (s) -- (t);
\draw[->] (t) -- (c);
\node[draw,rounded corners,below=1cm of s,align=center] (patch) {compiler patch\\$M_S\mapsto(S:=s)$};
\draw[->,dashed] (patch) -- (s);
\end{tikzpicture}
\caption{The stylised front-door graph and its programme-space intervention. The patch replaces only the smoking module; the remaining modules are executed unchanged.}
\label{fig:frontdoor}
\end{figure}

A modular programme implements
\begin{equation}
U\sim M_U,
\quad S:=g_S(U,E_S),
\quad T:=g_T(S,E_T),
\quad C:=g_C(T,U,E_C).
\end{equation}
Take $E_S,E_T,E_C$ mutually independent and independent of $U$, with $U$ the only common cause displayed. The observational law factorises as $P(u)P(s\mid u)P(t\mid s)P(c\mid t,u)$. The compiler for $\doop(S=s)$ replaces $g_S$ by $s$, so its output law for cancer is
\begin{equation}
P^{\doop(s)}(c)=\sum_t P(t\mid s)\sum_u P(c\mid t,u)P(u).
\label{eq:frontdoor-programme}
\end{equation}
The graph gives $P(u\mid t,s')=P(u\mid s')$, and therefore
\begin{align}
\sum_{s'}P(c\mid t,s')P(s')
&=\sum_{s',u}P(c\mid t,u)P(u\mid s')P(s')\\
&=\sum_uP(c\mid t,u)P(u).
\end{align}
Substitution proves equality of~\eqref{eq:frontdoor} and~\eqref{eq:frontdoor-programme}. This makes the distributional subsumption claim explicit for a nontrivial identifiable example. It does not establish that real tar measurements satisfy complete mediation or that this graph historically settled the smoking question. If neither the graph nor the programme is supplied, mechanism discovery remains a separate task requiring additional assumptions and evidence.

\section{Counterfactuals Across Programme Sets}
\label{sec:counterfactuals}

SCM counterfactuals should not be characterised as merely symbolic or non-executable. Given structural equations and an exogenous state $u$, the counterfactual $Y_x(u)$ is obtained constructively by replacing the equation for $X$ and evaluating the modified system. The familiar abduction--action--prediction procedure additionally conditions uncertainty over $u$ on observed evidence~\cite{Pearl2009}. The limitation is not the absence of mechanism in SCM semantics; it is that the mechanism is assumed, selected from a restricted class or left unidentified by the available distributions.

A programme-space formulation extends this semantics by maintaining uncertainty over mechanisms as well as exogenous states. Let $w(p,e\mid D)$ be a posterior weight on programme $p$ and exogenous input or seed $e$ after observing data $D$. For an admissible programme perturbation $\pi$, define
\begin{equation}
P_{\AID}(Y^{\pi}=y\mid D)
=
\sum_{p,e}w(p,e\mid D)
\mathbf 1\!\left\{\Exec(\pi(p),e)_Y=y\right\},
\label{eq:aid-counterfactual}
\end{equation}
with integration replacing the sum for continuous exogenous inputs or infinite random tapes. The same $e$ is held fixed between the factual and counterfactual executions after conditioning on $D$; resampling a new unrelated seed would describe a different individual rather than the same unit's counterfactual. When the posterior mass is concentrated on one SCM programme and $\pi$ is a variable-setting patch, Equation~\eqref{eq:aid-counterfactual} reduces to the SCM counterfactual distribution. When several structurally distinct programmes remain plausible, it propagates mechanism uncertainty rather than silently fixing one graph and one set of equations.

Compiler cost adds a notion of counterfactual modification size:
\begin{equation}
d_{\mathrm{cf}}(p,\pi)=\CE_U(p\to\pi(p)).
\label{eq:counterfactual-distance}
\end{equation}
This quantity can rank alternative interventions by the amount of code that must change, subject to domain constraints on admissible edits. It does not by itself determine ethical, physical or clinical feasibility. Nor does a smaller compiler necessarily imply a more causally correct counterfactual; it is a prior for minimal mechanism change that must be tested against perturbation data.

The relationship to SCMs is therefore one of conservative extension. SCMs correspond to a structured subset of modular programmes, and ordinary counterfactual surgery corresponds to a restricted patch grammar. AID broadens the programme prior, allows equation or module structure to change, and quantifies the transformation. It should not be described as making SCM counterfactuals executable for the first time; rather, it makes competing executable mechanisms and their edit costs explicit.

\section{Equations as Programmes and the Discovery of Dynamical Mechanisms}
\label{sec:equations}

Dynamical systems do not escape an algorithmic treatment. An ordinary differential equation
\begin{equation}
\dot x(t)=f(x(t),t;\theta),\qquad x(0)=x_0,
\label{eq:ode}
\end{equation}
is a finite symbolic description of a generator. To produce a finite-precision trajectory it must be paired with initial data, a time grid, an error tolerance and a solution procedure. Those ingredients form a programme.

\begin{proposition}[Equation-to-programme compilation]
\label{prop:ode-programme}
Suppose the initial-value problem~\eqref{eq:ode} has a unique solution remaining in a supplied compact domain on a computable finite interval $[0,T]$. Assume a computable vector field with a supplied Lipschitz bound in the state and an effective modulus in time, and computable initial data and parameters. Let $\mathcal D$ encode finite programmes for these inputs and effective bounds. For a finite rational observation grid $\mathcal H\subset[0,T]$ and integer $m\ge1$, a programme can return rational approximations $o_{\mathcal H,m}$ with error at most $2^{-m}$ at each grid point. In particular,
\begin{equation}
K_U(o_{\mathcal H,m})\le K_U(\langle\mathcal D,\mathcal H,m\rangle)+O(1).
\label{eq:ode-bound}
\end{equation}
\end{proposition}
\begin{proof}
Effective continuity provides computable bounds on local approximation error, and the Lipschitz bound controls propagation of those errors over the finite interval. A validated discretisation refines its time step and arithmetic precision until its global error bound is below $2^{-m}$. It queries the computable input descriptions only to the precisions needed and outputs values on the supplied grid. A fixed interpreter together with the tuple $(\mathcal D,\mathcal H,m)$ describes this procedure, proving~\eqref{eq:ode-bound}. These are effective well-posedness assumptions, not a claim that every formally written differential equation has a computable solution~\cite{Weihrauch2000}.
\end{proof}

At the level of the right-hand side, compilation parses an equation into an expression tree, translates arithmetic nodes to executable instructions, attaches the input/parameter interface, and couples the evaluator to a validated solver. Between equations, a compiler edits this expression tree while retaining the solver. In the other direction, any discrete programme admits a transition-equation description $z_{j+1}=F_p(z_j)$ on encoded configurations $z_j$; this is an exact description of computation, not necessarily a low-dimensional physical ODE. The relationship is a computability/semantics construction, not the Curry--Howard correspondence between proofs and typed programmes.

Conversely, a programme need not possess a unique or low-dimensional equation representation. Finite trajectories are compatible with infinitely many vector fields, and general computation may require enlarged continuous state spaces. Results showing that low-dimensional analytic maps and ODEs can simulate Turing machines establish expressive equivalence in principle, not a uniquely invertible programme-to-equation compiler~\cite{GracaZhong2021}. Practical equation discovery must therefore restrict the grammar of candidate expressions and validate them beyond the trace used for fitting.

AID can guide this restricted search. Let $E$ denote an equation tree and $\operatorname{Solve}(E;z_j)$ its trajectory under condition $z_j$. Given baseline and perturbed datasets $D_j$, one may rank candidate equations by
\begin{equation}
\mathcal J(E)
=
\lambda_D\Err\!\left(D_0,\operatorname{Solve}(E;z_0)\right)
+\lambda_K\widehat K(E)
+\lambda_P\sum_{j=1}^{J}
\Err\!\left(D_j,\operatorname{Solve}(\pi_j(E);z_j)\right),
\label{eq:equation-score}
\end{equation}
Here $\Err$ is a declared discrepancy between a trace and a prediction, the nonnegative weights $\lambda_D,\lambda_K,\lambda_P$ set the relative scales, and $\widehat K(E)$ is a grammar code length or a declared CTM/BDM surrogate on the encoded expression. This is a proposed regularised objective; arbitrary BDM scores do not automatically make it an exact Bayesian posterior. The first and third terms use actual observations across conditions, not predictions relabelled as new evidence. Existing symbolic and sparse regression methods already recover equations under restricted model assumptions~\cite{SchmidtLipson2009,BruntonProctorKutz2016}. The proposed AID component makes algorithmic description and programme-edit coherence explicit within that search.

\begin{algorithm}[ht]
\caption{AID-guided symbolic discovery of a dynamical equation}
\label{alg:equation-discovery}
\begin{algorithmic}[1]
\Require Baseline $(D_0,z_0)$; perturbation records $(\pi_j,D_j,z_j)_{j=1}^{J}$; finite-precision equation grammar $\mathcal G$; length budget $L$; execution budget $T_{\max}$; error tolerances and score weights
\Ensure Ranked candidate equations and compiler patches
\State Enumerate or sample equation trees $E\in\mathcal G$ in increasing code length up to $L$
\ForAll{candidate equations $E$}
    \State Solve $E$ at $z_0$ within $T_{\max}$; reject on failure; compute baseline error
    \For{$j=1$ to $J$}
        \State Apply the admissible equation patch $\pi_j$ to obtain $E_j$
        \State Solve $E_j$ at $z_j$ within $T_{\max}$; reject on failure; compute error against $D_j$
    \EndFor
    \State Estimate $\widehat K(E)$ and evaluate $\mathcal J(E)$ from~\eqref{eq:equation-score}
\EndFor
\State Retain a ranked or Pareto set balancing fit, code length and perturbation coherence
\State Search for equation-to-equation patches within declared length/time budgets
\State \Return ranked equations, uncertainties and compiler costs
\end{algorithmic}
\end{algorithm}

As a transparent example, exponential and logistic growth differ by one feedback term:
\begin{align}
E_0:&\quad \dot x=rx,\\
E_1:&\quad \dot x=rx-\frac rKx^2.
\end{align}
Here $K>0$ is carrying capacity, not Kolmogorov complexity $K_U$. A compiler from $E_0$ to $E_1$ inserts $-(r/K)x^2$ and supplies $K$ if it is not already available; the inverse deletes the term. The patch cost therefore includes the parameter description, not just an operation count. With shared parameters both edits can be short, so this example alone does not establish a universal direction of compiler asymmetry. Experiments spanning different initial conditions and the saturation region can discriminate the models when a short early-time trace cannot. This is the intended equation-discovery workflow, not a guarantee that every sparse law is uniquely recoverable.

Equations are therefore neither outside AID nor automatically discovered by it. They are a privileged, interpretable programming language for mechanisms. AID supplies a principled way to search, compare and perturb equations, while identifiability still depends on experimental coverage, grammar choice, measurement quality and computational resources.

\section{Evidence, Comparative Scope and Limitations}
\label{sec:evidence-limitations}

The programme is supported by a sequence of computational studies rather than by the universal theorem claimed in some informal presentations. CTM was developed to estimate algorithmic probability for short strings~\cite{DelahayeZenil2012,SolerToscanoEtAl2014}. BDM was analysed as a hybrid local-algorithmic and global-entropic approximation~\cite{ZenilEtAl2018BDM}. Entropy-deceiving graphs demonstrated representational failures of entropy-based complexity measures~\cite{ZenilKianiTegner2017}. Algorithmic generative models were applied to causal deconvolution across strings, cellular automata, images and networks~\cite{ZenilEtAl2019NMI}. Perturbation-based AID was evaluated on discrete systems and biological networks~\cite{ZenilEtAl2019iScience}, while algorithmically weighted mutations reproduced convergence, memory and modularity phenomena in evolutionary simulations~\cite{HernandezOrozcoEtAl2018}. These studies motivate the formal programme developed here; they do not establish unrestricted consistency for every computable causal process.

Table~\ref{tab:comparison} summarises the proper division of labour. The important distinction is not that one framework is scientific and another is not, but that they target different objects and offer different guarantees.

\begin{table}[ht]
\centering
\caption{Comparison of distributional causal inference, programme-space AID and equation discovery.}
\label{tab:comparison}
\small
\renewcommand{\arraystretch}{1.15}
\begin{tabularx}{\textwidth}{>{\raggedright\arraybackslash}p{2.4cm}*{3}{>{\raggedright\arraybackslash}X}}
\toprule
& \textbf{Do-calculus / SCM identification} & \textbf{Programme-space AID} & \textbf{Equation / symbolic-regression layer} \\
\midrule
Primary target & Interventional distributions; SCM semantics additionally defines counterfactuals & Posterior set of computable mechanisms and their responses to admissible edits & Compact equations whose solved trajectories fit baseline and perturbation data \\
Exact guarantee & Do-calculus completeness for its interventional identification domain; counterfactual identification is a separate problem & Exact embedding of computable SCM semantics; no universal finite-data discovery guarantee & Equation-to-programme compilation under effective well-posedness; converse is non-unique \\
Principal evidence & Graphical separation, observational or interventional distributions & Algorithmic prior, likelihood and perturbation coherence & Trajectory fit, symbolic simplicity and out-of-condition prediction \\
Main strength & Transparent estimands and mature identification theory & Can compare mechanisms inside one distributional equivalence class when extra structural evidence is available & Interpretable continuous-time dynamics and domain-law constraints \\
Main limitation & Graph/mechanism assumptions; distributionally equivalent mechanisms remain indistinguishable & Uncomputability, approximation error, representation and intervention dependence, high search cost & Restricted grammar, derivative estimation, non-identifiability from finite trajectories \\
\bottomrule
\end{tabularx}
\end{table}

Several limitations are fundamental. Exact algorithmic probability and Kolmogorov complexity are uncomputable. CTM is restricted by machine class and run-time cut-offs; BDM depends on block size, boundary treatment, decomposition and the finite CTM table. Universal-machine invariance gives additive-constant bounds at every length, but it does not give a uniform numerical approximation guarantee; those constants can alter rankings for short objects. Programme search is computationally expensive, while the posterior in~\eqref{eq:program-posterior} depends on an observation model and perturbation grammar that may encode substantive prior assumptions.

Finite data cannot uniquely identify arbitrary computable mechanisms. If two programmes predict the same observations under every admissible experiment, AID cannot distinguish them from those experiments either. A richer representation can retain information discarded by a summary, and a prior can prefer one mechanism, but neither creates new empirical information by itself.

More precisely, let $M$ be a random mechanism index, $D$ the observed data, $B$ background information, and $R$ computational randomness independent of $(M,D)$ given $B$. For any algorithmic output $A=F(D,B,R)$, including a CTM/AID programme set, conditional data processing gives
\begin{equation}
I(M;A\mid B)\le I(M;D\mid B).
\label{eq:aid-dpi}
\end{equation}
If a genuinely new experiment yields a response $E$, the available information instead satisfies
\begin{equation}
I(M;D,E\mid B)=I(M;D\mid B)+I(M;E\mid D,B).
\label{eq:new-evidence}
\end{equation}
These are standard information identities~\cite{CoverThomas2006}. The last term may be positive because the system, not merely the current simulator, supplied a new observation. Evaluating a programme can reveal consequences not previously computed, but simulations generated from fixed data and a fixed prior do not violate~\eqref{eq:aid-dpi}. AID's advantage must therefore lie in representation, effective use of structure, or informative experimental design, not in exemption from information conservation.

There is also a simple reason not to equate raw BDM with a Shannon entropy-rate estimator. Fix a binary block size $k$, a non-overlapping decomposition into $N$ blocks and a finite table/back-off bound $\CTM(b)\le c_k$ for every block. There are at most $2^k$ distinct blocks, so~\eqref{eq:bdm} directly gives
\begin{equation}
\BDM_k(o)\le2^k(c_k+\log_2N),\qquad
\frac{\BDM_k(o)}{Nk}\longrightarrow0
\quad(N\to\infty,\ k\text{ fixed}).
\label{eq:bdm-fixed-block}
\end{equation}
This elementary bound applies even to typical independent fair-bit data. Thus fixed-block raw BDM is not a lossless code for the full ordering and does not converge per symbol to one bit merely by increasing the input length. Recovering arrangement information requires a richer decomposition, an explicit arrangement code, or a separately defined statistical estimator. This does not negate BDM's local algorithmic sensitivity; it specifies what its multiplicity term does and does not measure.

The causal interpretation of compiler cost likewise requires care. A short patch indicates syntactic or algorithmic proximity in the chosen representation. It becomes causal evidence only when the patch is local to a defensible module, corresponds to an admissible intervention, and predicts observed responses. Obfuscated code can make simple mechanisms appear distant; canonicalisation and representation-robustness tests are therefore essential. Equations pose the same issue because algebraically equivalent forms may have different syntax trees.

These limitations suggest concrete falsification tests. On benchmarks with known generators, AID should recover or retain the true mechanism more often than entropy-only and distribution-only baselines at matched data and computational budgets. On standard back-door and front-door SCM benchmarks, the modular programme implementation should reproduce identified effects numerically within estimation error. On pairs of interventionally equivalent but structurally different mechanisms such as Proposition~\ref{prop:xor}, AID should remain uncertain unless supplied with unit-level evidence, new observables or perturbations that separate the pair. On equation-discovery tasks, perturbation-coherent scoring should improve out-of-condition prediction relative to fit-only symbolic regression. Failure on these tests would limit the proposed empirical advantages; it would not by itself refute the exact representational embedding theorem.

\section{Discussion and Conclusion}

Pearl's interventionist programme made a decisive advance by turning causal assumptions into explicit mathematical objects and by separating observation from action. Its completeness theorem is one of the strongest results in causal inference. The theorem is also narrower than a general theory of mechanism: it determines when an interventional distribution follows uniquely from a graph and available distributions, not when a graph, equation or programme follows uniquely from nature.

The exact XOR construction shows why the distinction is not merely philosophical. Two mechanisms can agree on every observational and permitted interventional distribution while disagreeing on whether changing $X$ changes $Y$ at every fixed exogenous state. No distribution-only method can recover a distinction that has been averaged away. Normal computable sequences and entropy-deceiving graph descriptions supply a complementary lesson: statistical randomness of an observation does not entail absence of a concise generator.

AID addresses the richer target by moving the hypothesis space from distributions alone to programmes and by making perturbation coherence central. CTM and BDM provide resource-bounded estimators, not exact solutions. Conditional AID through compiler costs quantifies how candidate mechanisms must change, but its causal force depends on modularity and admissible interventions. The framework is therefore more demanding than statistical adjustment: it pays for a larger causal target with a larger computational and modelling burden.

The relationship to \emph{do}-calculus is constructive rather than dismissive. Every computable acyclic SCM can be compiled into a modular programme, and every variable-setting intervention becomes a short local patch with exactly the same output distribution. Thus the operational contribution of \emph{do}-calculus is preserved. What changes is the level at which uncertainty is represented: AID permits a posterior over mechanisms, structural programme edits, compiler distances and equation synthesis in addition to ordinary distributional queries.

Solomonoff-style prediction does not imply that one syntactic true programme receives posterior probability one, and current CTM/BDM approximations do not possess a theorem guaranteeing recovery of every computable causal structure. The claim is that the proposed programme-space formulation includes the computable acyclic SCM subclass, preserves its interventions, and makes a broader hypothesis and edit language available. This is a relative representational generalisation, not proof that every finite implementation outperforms every statistical learner. Its empirical value depends on how that representation and its prior improve prediction and discrimination under a stated experimental budget. This reframing makes the paper's central thesis both stronger and more precise: \emph{do}-calculus is complete for distributional identification, but incomplete when elevated to a complete theory of mechanistic causation.

\end{document}